\documentclass[11pt]{amsart}
\usepackage{fullpage,mathtools,longtable}
\usepackage{amsmath,amssymb,amsfonts,amsthm}
\usepackage{url,xcolor}
\usepackage{tikz}
\usetikzlibrary{arrows.meta,decorations.markings}
\definecolor{hot}{RGB}{65,105,225}
\usepackage[colorlinks=true,linkcolor=hot,
citecolor=hot,urlcolor=hot]{hyperref}
\newcommand{\subs}[1]{\subsection{#1}}

\newtheorem*{conjecture}{Yano's conjecture}
\newtheorem*{maintheorem}{Main Theorem}
\newtheorem{theorem}{Theorem}

\theoremstyle{definition}
\newtheorem*{remark}{Remark}
\newtheorem{example}{Example}
\hypersetup{pdftitle={Generic b-exponents of irreducible plane curves and Yano's conjecture}}
\title{Generic \(b\)-exponents of irreducible plane curves and Yano's conjecture}
\date{}

\author{Quan Shi}
\address{Department of Mathematical Sciences, Tsinghua University, Beijing, 100084, P. R. China.}
\email{shiq24@mails.tsinghua.edu.cn / thusq20@gmail.com}

\author{Aoyu Ying}
\address{Zhili College, Tsinghua University, Beijing, 100084, P. R. China.}
\email{yay23@mails.tsinghua.edu.cn}

\author{Huaiqing Zuo}
\address{Department of Mathematical Sciences, Tsinghua University, Beijing, 100084, P. R. China.}
\email{hqzuo@mail.tsinghua.edu.cn}

\begin{document}
	\begin{abstract}
		We formulate and prove a corrected version of Yano’s conjecture on the generic \(b\)-exponents of irreducible plane curve singularities, amending the statement given by Blanco.
	\end{abstract}
	\maketitle
	
	\subs{\bf Introduction}
	
	Let \(f\in\mathbb C\{x,y\}\) be a reduced equation of an irreducible plane
	curve at the origin with Puiseux characteristic \((\beta_0,\ldots,\beta_g)\),
	\(\beta_0=n\), and primitive parametrization
	\[
	x=s^n,\qquad y=Y(s)=\sum_{j>n}c_j^{\mathrm P} s^j,\qquad Y\in\mathbb C\{s\}.
	\]
	Here \(n\) is the called multiplicity of the branch, and primitivity means that
	\(\gcd(\{n\}\cup\{j:c_j^{\mathrm P}\ne0\})=1\).

	Yano's conjecture \cite{yano} concerns the \(b\)-exponents of
	a generic member of a \(\mu\)-constant family through \(f\).
	We refer the reader to \cite{blanco} for an excellent introduction
	to this conjecture.
	Here \(\mu(f)=\dim_{\mathbb C}\mathbb C\{x,y\}/\bigl(\partial f/\partial x,\partial f/\partial y\bigr)\) is the Milnor
	number of \(f\). A family \(f_\tau\) with \(f_0=f\) is \(\mu\)-constant
	if \(\mu(f_\tau)=\mu(f)\) for all sufficiently small \(\tau\).
	A property holds generically in the family if it holds on a dense open
	subset of the parameter space.

	Blanco proposed a proof of Yano's conjecture in \cite[Theorem~17.5]{blanco}.
	However, the argument leaves a gap when the same candidate \(b\)-exponent
	\(\theta=(k_i+1+\nu)/N_i\) in \cite[(17.4)]{blanco} occurs for
	several distinct indices \(i\). The nonvanishing of the class
	associated with each rupture divisor does
	not imply that these classes are linearly independent in the graded
	piece \(F_{\theta-1}\) (cf.~\cite[\S7]{blanco}). This is not merely a gap in the proof: the multiplicity formula in \cite[(17.4)]{blanco} is false in general. In \S 8, we give a counterexample to Yano's conjecture in the formulation of \cite[\S11]{blanco}. We also formulate and prove a corrected version of the conjecture.
	
	\smallskip
	
	Since the \(b\)-exponents and their multiplicities are invariant under
	analytic changes of coordinates and multiplication by a unit, we may
	assume that \(f\) is the monic Weierstrass polynomial
	\(f(x,y)=\prod_{\zeta^n=1}(y-Y(\zeta x^{1/n}))\). We first recall the notation needed to state Yano's conjecture.
	
	Following \cite[(11.1) and \S16]{blanco}, set
	\(e_0=n\) and, for \(1\le i\le g\), define
	\[
	\beta_i=\min\{j>\beta_{i-1}:c_j^{\mathrm P}\ne0,\ e_{i-1}\nmid j\},
	\qquad e_i=\gcd(e_{i-1},\beta_i).
	\]
	Then \(e_i=\gcd(\beta_0,\ldots,\beta_i)\), and we stop at \(e_g=1\).
	For \(1\le i\le g\), we retain the notation \(n_i,m_i\) and
	abbreviate \(n_1\cdots n_i\) by \(\widehat n_i\). Thus
	\[
	n_i=\frac{e_{i-1}}{e_i},\qquad m_i=\frac{\beta_i}{e_i},\qquad
	\widehat n_i=\frac{n}{e_i}.
	\]
	The value semigroup
	\(\{\operatorname{ord}_s h(s^n,Y(s)):h\in\mathbb C\{x,y\}\setminus(f)\}\)
	has minimal generators
	\[
	\bar\beta_0=n,\qquad \bar\beta_1=\beta_1,\qquad
	\bar\beta_i=n_{i-1}\bar\beta_{i-1}+\beta_i-\beta_{i-1}
	\quad(2\le i\le g).
	\]
	In the minimal embedded resolution of \(\{f=0\}\), let \(E_1,\ldots,E_g\)
	be the rupture divisors in order of appearance. These are the exceptional
	components meeting the rest of the reduced total transform in three points.
	Writing \(N_i\) and \(k_i\) for the coefficients of \(E_i\) in the
	total transform and the relative canonical divisor, respectively, we have
	\(N_i=n_i\bar\beta_i\) and \(k_i+1=m_i+\widehat n_i\)
	(cf.~\cite[(9.1) and pp.~454--455]{blanco}).
	
	For \(a\in\mathbb Q\cap(0,1)\), set \(\lambda=e^{2\pi\mathrm i a}\)
	and take positive monodromy to be the action on the first homology
	of the Milnor fiber induced by a counterclockwise turn around \(0\).
	Write \(\nu_i=N_i a-k_i-1\), so that
	\(a=(k_i+1+\nu_i)/N_i\) (cf.~\cite[\S10, after (10.5)]{blanco}), and set
	\[
	I(a)=\{1\le i\le g:N_i a\in\mathbb Z,\
	\bar\beta_i a\notin\mathbb Z,\ e_{i-1}a\notin\mathbb Z\},
	\qquad m(a)=|I(a)|.
	\]
	
	The number \(m(a)\) is the multiplicity of \(\lambda\) as a monodromy
	eigenvalue (cf.~\cite[p.~459, after (17.1)]{blanco}). Write \(\rho_f(\theta)\)
	for the multiplicity of \(\theta \in (0,2)\) as a \(b\)-exponent of \(f\)
	(see \S\ref{sec:dimensions} for the definition).
	
	\begin{conjecture}[{\cite{yano}, in the formulation of \cite[\S11]{blanco}}]
		Every such \(f\) admits a \(\mu\)-constant deformation whose generic
		member has \(b\)-exponent multiplicities
		\[
		\rho_{\mathrm{Yano}}(a)=\#\{i\in I(a):\nu_i\ge0\},\qquad
		\rho_{\mathrm{Yano}}(a+1)=m(a)-\rho_{\mathrm{Yano}}(a)
		\]
		for all \(a\in\mathbb Q\cap(0,1)\).
	\end{conjecture}
	
	\begin{remark}
		The formulas for \(\rho_{\mathrm{Yano}}\) follow by counting how many
		times each exponent occurs in Blanco's list \cite[(17.4)]{blanco}.
		To see this, fix \(i\in I(a)\). For both \(\theta=a\) and \(\theta=a+1\),
		we have \(\bar\beta_i\theta\notin\mathbb Z\) and \(e_{i-1}\theta\notin\mathbb Z\).
		Thus \(i\) contributes \(\theta\) precisely when the equation
		\(\theta=(k_i+1+\nu)/N_i\) has an integer solution \(\nu\) with
		\(0\le\nu<N_i\). Solving for \(\nu\) gives
		\[
		\nu=N_i\theta-(k_i+1)=
		\begin{cases}
			\nu_i & \text{if }\theta=a,\\
			\nu_i+N_i & \text{if }\theta=a+1.
		\end{cases}
		\]
		Since \(0<N_i a<N_i\) and \(0<k_i+1=m_i+\widehat n_i<2m_i\le N_i\),
		their difference \(\nu_i=N_i a-(k_i+1)\) lies in \((-N_i,N_i)\).
		If \(\nu_i\ge0\), only \(\nu_i\) lies in \([0,N_i)\), so \(i\) contributes
		\(a\). If \(\nu_i<0\), only \(\nu_i+N_i\) lies in \([0,N_i)\), so \(i\)
		contributes \(a+1\).
	\end{remark}
	
	%	Blanco proposed a proof of this conjecture in \cite[Theorem~17.5]{blanco}.
	%	The argument leaves a gap when the same candidate \(b\)-exponent
	%	\(\theta=(k_i+1+\nu)/N_i\) in \cite[(17.4)]{blanco} occurs for
	%	several distinct indices \(i\). The nonvanishing of the class
	%	associated with each rupture divisor does
	%	not imply that these classes are linearly independent in the graded
	%	piece \(F_{\theta-1}\) (cf.~\cite[\S7]{blanco}). In \S\ref{sec:example}
	%	we give a counterexample to the conjecture.
	
	\smallskip
	
	In this paper, we prove a corrected version of Yano's conjecture.
	The characteristic Puiseux exponents still determine the generic
	\(b\)-exponents and their multiplicities. To compute the multiplicity
	of \(a\), we replace the count of rupture divisors by the generic
	rank of a period matrix or, equivalently, the maximum
	size of a matching in a bipartite graph.
	
	Take \(M=\max\{\beta_g,e_1N_1,\ldots,e_gN_g\}\).
	The coefficients \((c_{n+1}^{\mathrm P},\ldots,c_M^{\mathrm P})\) of
	Puiseux series with the given characteristic range over
	\[
	\mathcal W_M=\prod_{j=n+1}^{M} W_j,\qquad
	W_j=
	\begin{cases}
		\mathbb C^\ast & j=\beta_i,\quad 1\le i\le g,\\
		\{0\} & \beta_i<j<\beta_{i+1},\quad e_i\nmid j,\quad 0\le i<g,\\
		\mathbb C & \text{otherwise}.
	\end{cases}
	\]
	Let \(r(a)\) be the maximum rank over \(\mathcal W_M\) of the period
	matrix \(M_a\) defined in \S\ref{sec:periods}.
	Equivalently, \(r(a)\) is the
	maximum size of a matching in the graph \(G_a\) of \S\ref{sec:matching}.

	\begin{maintheorem}
		There is a nonempty Zariski open subset \(\mathcal U\subset\mathcal W_M\)
		such that, for every \(f\) with \((c_{n+1}^{\mathrm P},\ldots,c_M^{\mathrm P})\in\mathcal U\),
		we have
		\begin{equation}\label{eq:generic}
			\rho_f(a)=r(a),\qquad \rho_f(a+1)=m(a)-r(a)
			\qquad (a\in\mathbb Q\cap(0,1)).
		\end{equation}
		Both \(m(a)\) and \(r(a)\) depend only on the Puiseux characteristic.
		
		In particular, every \(f\) of this characteristic admits a
		one-parameter \(\mu\)-constant deformation \(f_\tau\) with \(f_0=f\)
		for which \eqref{eq:generic} holds whenever \(0<|\tau|\ll1\).
	\end{maintheorem}

	\subsection*{Acknowledgments}
	We thank Qiyue Tang for assistance with the use of AI. This work was supported by BJNSF  1252009, NSFC  125B2004, NSFC 126B1026, NSFC  12671056.
	
	\subs{\bf From multiplicities to dimensions}\label{sec:dimensions}
	Let \(f\in\mathbb C\{x,y\}\) be as in \S1. As in
	\cite[\S\S1--2]{blanco}, take a Milnor representative \(f:X\to T\),
	put \(T'=T\setminus\{0\}\) and \(X_t=f^{-1}(t)\), and denote the
	positive monodromy on \(H=H_1(X_t,\mathbb C)\) by \(h_*\).
	On a sector \(S\subset T'\), identify \(H\) with the space of flat
	sections \(\delta(t)\) of the homology local system.
	Write \(H_\lambda=\ker(h_*-\lambda I)\).
	
	For \(\theta\in\mathbb Q_{>0}\), let \([t^{\theta-1}]\) extract the coefficient
	of \(t^{\theta-1}\) in the period expansion \cite[(3.4)]{blanco}. Put
	\[
	C_\theta(\delta,h)=[t^{\theta-1}]\int_{\delta(t)}\frac{h\,dx\wedge dy}{df},
	\qquad \mathcal P_\theta=\{C_\theta(-,h):h\in\mathbb C\{x,y\}\}\subseteq H^*.
	\]
	Set \(\mathcal P_\theta=0\) for \(\theta\le0\). We claim that for every
	\(a\in\mathbb Q\cap(0,1)\),
	\begin{equation}\label{eq:dimensions}
		\rho_f(a)=\dim \mathcal P_a,\qquad \rho_f(a+1)=m(a)-\dim \mathcal P_a.
	\end{equation}
	
	Let \(\Omega^j\) denote the \(\mathbb C\{x,y\}\)-module of germs of holomorphic
	\(j\)-forms at the origin. The Brieskorn lattice is
	\(H''_f=\Omega^2/(df\wedge d\mathbb C\{x,y\})\).
	For \(v=[\omega]\in H''_f\), write
	\(P_\delta(v)(t)=\int_{\delta(t)}\frac{\omega}{df}\).
	We use the Gelfand--Leray convention of \cite[\S3, (3.1)--(3.2)]{blanco},
	so \(\omega/df=\xi|_{X_t}\) for \(\xi\wedge df=\omega\).
	Adding \(df\wedge dg\) to \(\omega\) adds \(-dg\) to \(\omega/df\)
	on \(X_t\), so the period is well defined.
	
	For a plane branch, \(h_*\) is semisimple and \(1\) is not
	an eigenvalue \cite[\S4.3]{saito}.
	By semisimplicity, no logarithmic terms occur in the period expansion
	\cite[(5.2)]{blanco}. Thus, on \(S\), we have the following expansion
	(see \cite[\S3.1, p.~21]{vanStraten})
	\[
	P_\delta(v)(t)
	=\sum_{\theta\in\mathbb Q_{>0}} c_\theta(v,\delta)\,t^{\theta-1}.
	\]
	In particular,
	\(\mathcal P_\theta=\{c_\theta(v,-):v\in H''_f\}\). Since \(f=t\) on \(X_t\),
	\(C_{\theta+1}(-,fh)=C_\theta(-,h)\), so \(\mathcal P_\theta\subseteq \mathcal P_{\theta+1}\).
	
	Continuing the period once counterclockwise around \(0\) gives
	\(C_\theta(h_*\delta,h)=e^{2\pi\mathrm i \theta}C_\theta(\delta,h)\).
	Thus every functional in \(\mathcal P_\theta\) vanishes on \(H_{\lambda'}\)
	whenever \(\lambda'\ne e^{2\pi\mathrm i \theta}\).
	Since \(1\) is not an eigenvalue of \(h_*\), we have \(\mathcal P_\theta=0\) for
	every positive integer \(\theta\). For \(a\in\mathbb Q\cap(0,1)\) and
	\(\lambda=e^{2\pi\mathrm i a}\), restriction to \(H_\lambda\)
	identifies \(\mathcal P_{a+k}\) with a subspace of \(H_\lambda^*\) for every \(k\ge0\).
	The period coefficients span \(H^*\) by \cite[Lemma~4]{varchenko}
	(see also \cite[Lemma~4.1]{blanco}). Restricting to \(H_\lambda\)
	and using the above inclusions, we obtain
	\begin{equation}\label{eq:period-flag}
		\mathcal P_a\subseteq \mathcal P_{a+1}\subseteq\cdots,\qquad
		H_\lambda^*=\sum_{k\ge0}\mathcal P_{a+k}=\bigcup_{k\ge0}\mathcal P_{a+k}.
	\end{equation}
	
	On \(H''_f\), \(t\) acts by multiplication by \(f\).
	Extend \(P_\delta\) to \(H''_f[t^{-1}]\) by
	\(P_\delta(t^{-k}v)=t^{-k}P_\delta(v)\) for \(k\ge0\).
	The Gauss--Manin connection \(\partial_t\) on \(H''_f[t^{-1}]\)
	is characterized by \(P_\delta(\partial_t v)=\frac{d}{dt}P_\delta(v)\)
	for every flat cycle \(\delta\) (cf.~\cite[\S\S4 and 6]{blanco}).
	As in \cite[\S7]{blanco}, the saturation of the Brieskorn lattice is
	\[
	\widetilde H''_f=\sum_{k\ge0}(t\partial_t)^k H''_f\subset H''_f[t^{-1}].
	\]
	The \(b\)-exponents of \(f\) are the eigenvalues of \(\partial_t t\) on
	\(\widetilde H''_f/t\widetilde H''_f\), counted with algebraic multiplicity.
	We denote the multiplicity of \(\theta\) by \(\rho_f(\theta)\).
	We first establish the general identity
	\begin{equation}\label{eq:period-jump}
		\rho_f(\theta)=\dim \mathcal P_\theta-\dim \mathcal P_{\theta-1}
		\qquad (\theta\in\mathbb Q_{>0}).
	\end{equation}
	Indeed, for \(\omega=h\,dx\wedge dy\), the functional \(C_\theta(-,h)\)
	is the coefficient \(A^\omega_{\theta-1,0}\) in \cite[(4.1)]{blanco}.
	Since there are no logarithmic terms, our \(\mathcal P_\theta\) is the fiber of
	the local system denoted by \(S_{\theta-1}\) in \cite[\S4]{blanco}.
	Thus the graded piece \(F_{\theta-1}\) in \cite[\S7]{blanco} has fiber
	\(\mathcal P_\theta/\mathcal P_{\theta-1}\). By Varchenko's theorem
	\cite[Theorem~13]{varchenko}, in the form of \cite[Theorem~7.2]{blanco},
	the algebraic multiplicity of \(\theta-1\) as an eigenvalue of \(t\partial_t\) on
	\(\widetilde H''_f/t\widetilde H''_f\) is the dimension of this fiber.
	Since \(\partial_t t=t\partial_t+1\), this multiplicity is \(\rho_f(\theta)\),
	proving \eqref{eq:period-jump}.
	
	By \cite[Introduction, Theorems~7.1--7.2 and the discussion following
	(17.1)]{blanco}, \(\rho_f(a)+\rho_f(a+1)=m(a)\).
	Since \(\mathcal P_{a-1}=0\), \eqref{eq:period-jump} gives
	\(\rho_f(a)=\dim \mathcal P_a\), proving \eqref{eq:dimensions}.
	
	\smallskip
	
	It remains to compute \(\dim \mathcal P_a\). We do so by evaluating the
	functionals \(C_a(-,h)\) on a basis of~\(H_\lambda\).
	
	\subs{\bf Prescribed cycles}\label{sec:cycles}
	
	Fix \(a\in\mathbb Q\cap(0,1)\) and let \(\lambda\) be as in \S1.
	For each \(i\in I(a)\), we construct a cycle \(\delta_i(t)\) in \(X_t\)
	by lifting a Pochhammer cycle on \(E_i^\circ\). The \(\lambda\)-components
	\(\gamma_i\) of the resulting classes \(\delta_i\in H\) form a basis
	of \(H_\lambda\).
	
	\smallskip
	\subsubsection{The covering of \(E_i^\circ\).}
	In the Puiseux chart (cf.~the truncations in
	\cite[\S\S2.1 and 2.4]{blanco-roots}), we have
	\begin{equation}\label{eq:chart}
		x=u^{\widehat n_i},\quad y=\phi_i(u)+u^{m_i}z,\quad
		\phi_i(u)=\sum_{j<\beta_i}c_j^{\mathrm P} u^{j/e_i},\qquad
		f(x,y)=u^{N_i}F_i(u,z).
	\end{equation}
	We have \(\phi_i\in\mathbb C[u^{n_i}]\) by the definition of the
	characteristic exponents. Direct substitution gives
	\begin{equation}\label{eq:Fzero}
		F_i(0,z)=C_i\prod_{\zeta^{e_{i-1}}=1}(z-c_{\beta_i}^{\mathrm P}\zeta^{\beta_i})
		=C_i\bigl(z^{n_i}-(c_{\beta_i}^{\mathrm P})^{n_i}\bigr)^{e_i},
	\end{equation}
	where \(C_i\ne0\) is the product of the leading coefficients of
	the remaining conjugate factors.
	
	The rupture divisor \(E_i\simeq\mathbb P^1\) meets the other components
	of the total transform in three points.
	We identify \(E_i^\circ\) with
	\(\mathbb P^1\setminus\{0,1,\infty\}\).
	In the chart of the \(i\)-th weighted blow-up, the point
	\([1:z]\) on the weighted projective line maps to
	\([1:z^{n_i}]\) on \(\mathbb P^1\)
	\cite[\S2.3, p.~15]{artal}. Thus \(w=z^{n_i}\) is a coordinate
	on \(E_i^\circ\).
	By \eqref{eq:Fzero}, all zeros of \(F_i(0,z)\) map to
	the point \(w=\bigl(c_{\beta_i}^{\mathrm P}\bigr)^{n_i}\). Setting \(v=w/\bigl(c_{\beta_i}^{\mathrm P}\bigr)^{n_i}\)
	sends this point to \(1\) and gives the map
	\[
	\pi_i:\mathbb C\setminus\bigl(\{0\}\cup\{z:z^{n_i}=(c_{\beta_i}^{\mathrm P})^{n_i}\}\bigr)
	\longrightarrow E_i^\circ,\qquad z\longmapsto v=(z/c_{\beta_i}^{\mathrm P})^{n_i}.
	\]
	The action of \(\mu_{n_i}\) by \((u,z)\mapsto(\zeta u,\zeta^{-m_i}z)\)
	preserves \eqref{eq:chart}. It acts freely on the domain of \(\pi_i\),
	and its orbits are precisely the fibers of \(\pi_i\)
	since \(\gcd(m_i,n_i)=1\). Thus \(\pi_i\) is the quotient map and
	an \(n_i\)-sheeted unramified covering.
	
	\smallskip
	\subsubsection{Lifting the Pochhammer cycle.}
	Let \(L_0,L_1\) be the positive meridians about \(0,1\) based at \(1/2\).
	Choose a smooth parametrization \(v(r)\), \(r\in S^1=\mathbb R/\mathbb Z\),
	of \(\mathcal C_i=L_0L_1L_0^{-1}L_1^{-1}\), following the solid loops
	from left to right. We take all derivatives of positive order to
	vanish at the joins.
	\begin{center}
		\begin{tikzpicture}[
			pathloop/.style={draw=hot!70!black,line width=.95pt,
				postaction={decorate},decoration={markings,
					mark=at position .25 with {\arrow{Stealth[length=5pt,width=4.5pt]}},
					mark=at position .75 with {\arrow{Stealth[length=5pt,width=4.5pt]}}}},
			ghostloop/.style={draw=black!32,thin,densely dashed}]
			% Positive meridians are counterclockwise; inverses are clockwise.
			\foreach \offset/\side/\turn/\word in
			{0/-1/360/{L_0},3.75/1/360/{L_1},
				7.5/-1/-360/{L_0^{-1}},11.25/1/-360/{L_1^{-1}}}{
				\begin{scope}[xshift=\offset cm]
					\draw[ghostloop] (0,0) -- ({-.36*\side},0);
					\draw[ghostloop] ({-.92*\side},0) circle (.56);
					\draw[hot!70!black,line width=.95pt] (0,0) -- ({.36*\side},0);
					\begin{scope}[shift={({.92*\side},0)}]
						\draw[pathloop] (.56,0) arc (0:\turn:.56);
					\end{scope}
					\foreach \pos/\val in {-.92/0,.92/1}{
						\draw[fill=white,line width=.6pt] (\pos,0) circle (1.7pt);
						\node[font=\footnotesize] at (\pos,-.25) {\(\val\)};
					}
					\fill (0,0) circle (1.65pt);
					\node[font=\footnotesize] at (0,-.28) {\(\tfrac12\)};
					\node at (0,-.98) {\(\word\)};
				\end{scope}
			}
		\end{tikzpicture}
	\end{center}
	\noindent
	Choose \(z(0)\in\pi_i^{-1}(1/2)\) and lift \(\mathcal C_i\) by continuing
	\(z(r)=c_{\beta_i}^{\mathrm P}v(r)^{1/n_i}\) from this initial value.
	The lift \(\widetilde{\mathcal C}_i:r\mapsto z(r)\) is closed because
	\(\mathcal C_i\) is a commutator and the covering group is abelian.
	
	\smallskip
	\subsubsection{Lifting \(\widetilde{\mathcal C}_i\) to \(X_t\).}
	To lift \(\widetilde{\mathcal C}_i\) to \(X_t\), we must solve
	\(u^{N_i}F_i(u,z(r))=t\) continuously along the path.
	By \eqref{eq:Fzero}, \(F_i(0,z(r))=C_i \bigl(c_{\beta_i}^{\mathrm P}\bigr)^{n_i e_i}(v(r)-1)^{e_i}\).
	Thus a local \(N_i\)-th root of \(F_i(0,z)\) is a constant times
	\((v-1)^{e_i/N_i}\). Continuation along \(L_0\) leaves this power
	unchanged, while \(L_1\) multiplies it by \(e^{2\pi\mathrm i e_i/N_i}\).
	The inverse loops undo these factors, so the root returns to its
	initial germ along \(\widetilde{\mathcal C}_i\). Write \(A_0(r)\) for
	its value at \(z(r)\).
	For small \(u\), continue this choice by setting
	\[
	A(u,r)=A_0(r)
	\left(\frac{F_i(u,z(r))}{F_i(0,z(r))}\right)^{1/N_i}.
	\]
	The quotient stays uniformly close to \(1\) by compactness, so
	we take the root near \(1\). In particular, \(A(u,0)=A(u,1)\).
	
	Fix a branch of \(t^{1/N_i}\) on the sector \(S\) of \S\ref{sec:dimensions}.
	Since \(\partial_u(uA(u,r))|_{u=0}=A_0(r)\ne0\), the equation
	\(uA(u,r)=t^{1/N_i}\) has a unique small solution, locally holomorphic
	in \(t^{1/N_i}\) and \(z\) by the implicit function theorem.
	By compactness we can shrink the radius of \(S\) once for the entire path.
	By uniqueness, the local solutions agree on overlaps and at the
	identified endpoints. They therefore define a continuous
	function \(u_i(t,r)\) on \(S\times S^1\), holomorphic in \(t\).
	
	For each \(r\), let \(u=u(t,z)\) be the local holomorphic solution
	near \(z(r)\) satisfying \(u(t,z(r))=u_i(t,r)\). Set
	\begin{equation}\label{eq:lift-map}
		\Phi_{i,t}(z)=\bigl(u^{\widehat n_i},\phi_i(u)+u^{m_i}z\bigr),\qquad
		\delta_i(t)(r)=\Phi_{i,t}(z(r))\in X_t.
	\end{equation}
	The cycles \(\delta_i(t)\) vary smoothly with \(t\), so
	\(t\mapsto[\delta_i(t)]\) defines a flat section \(\delta_i\in H\).
	
	\smallskip
	\subsubsection{Pullback of the period integral.}
	For \(h\in\mathbb C\{x,y\}\), put
	\(h_i^{\mathrm{pb}}(u,z)=h(u^{\widehat n_i},\phi_i(u)+u^{m_i}z)\).
	Since \(dx\wedge dy=\widehat n_i u^{k_i}\,du\wedge dz\) and
	\(dz\wedge df=-\partial_u(u^{N_i}F_i(u,z))\,du\wedge dz\),
	the convention \(\xi\wedge df=h\,dx\wedge dy\) gives
	\[
	\Phi_{i,t}^*\left(\frac{h\,dx\wedge dy}{df}\right)=g_{i,h}(t,z)\,dz,
	\qquad
	g_{i,h}(t,z)=-\frac{\widehat n_i h_i^{\mathrm{pb}}(u,z)u^{k_i}}
	{\partial_u\!\left(u^{N_i}F_i(u,z)\right)},
	\]
	with \(u\) as in \eqref{eq:lift-map}. The denominator is nonzero for
	small \(t\ne0\) since \(F_i(0,z)\ne0\) along the path. Integrating
	along \(\widetilde{\mathcal C}_i\) gives
	\begin{equation}\label{eq:pullback}
		\int_{\delta_i(t)}\frac{h\,dx\wedge dy}{df} = \int_{\widetilde{\mathcal C}_i} \Phi_{i,t}^*\left(\frac{h\,dx\wedge dy}{df}\right) 
		=\int_{\widetilde{\mathcal C}_i}g_{i,h}(t,z)\,dz.
	\end{equation}
	
	\smallskip
	\subsubsection{Nonvanishing of the eigenprojection.}
	Let \(\pi:\bar X\to X\) be the
	embedded resolution, put \(\bar f=f\circ\pi\), and identify
	\(\bar X_t=\bar f^{-1}(t)\) with \(X_t\) via \(\pi\) for \(t\ne0\).
	For each \(i\in I(a)\), remove three small open discs about
	\(0,1,\infty\) from \(E_i\) to obtain a compact surface \(P_i\)
	containing \(\mathcal C_i\) in its interior. Choose pairwise disjoint
	tubular neighborhoods \(U_i\) over the \(P_i\) and set
	\[
	\bar X_{i,t}=U_i\cap\bar f^{-1}(t),\qquad
	j_i:\bar X_{i,t}\hookrightarrow\bar X_t.
	\]
	For sufficiently small \(t\in S\), the cycle \(\delta_i(t)\) lies in
	\(\bar X_{i,t}\), since \(u_i(t,r)\to0\) uniformly in \(r\) in
	\eqref{eq:lift-map} and \(v(r)\in\operatorname{int}P_i\).
	
	The projection \(\bar X_{i,t}\to P_i\) is an \(N_i\)-sheeted covering.
	Write \(\bar h'_i\) for the restriction of the geometric monodromy
	to \(\bar X_{i,t}\), denoted by \(\bar h'\) in \cite[\S14, p.~449]{blanco}.
	It permutes the sheets cyclically, and under the identification via
	\(\pi\) we have \((j_i)_*(\bar h'_i)_*=h_*(j_i)_*\)
	by \cite[(14.1)]{blanco}.
	Put \(H^{(i)}=H_1(\bar X_{i,t},\mathbb C)\) and let \(P_\lambda\)
	denote the projection onto the \(\lambda\)-eigenspace \(H^{(i)}_\lambda\)
	of \((\bar h'_i)_*\). Then \(\gamma_i:=(j_i)_*P_\lambda[\delta_i(t)]\)
	is the \(\lambda\)-component of \(\delta_i\) in \(H\).
	
	Let \(x_0=\delta_i(t)(0)\) be the starting point of \(\delta_i(t)\)
	in the fiber over \(1/2\in P_i\). Since \(\bar h'_i\) cyclically permutes
	the \(N_i\) points of this fiber, we label the sheet through
	\(x_k:=(\bar h'_i)^k(x_0)\) by \(k\in\mathbb Z/N_i\mathbb Z\).
	For \(p\in\{0,1,\infty\}\), define \(s_{i,p}\) by requiring that the lift
	of a positive meridian about \(p\) starting at \(x_0\) end at \(x_{s_{i,p}}\).
	Let \(D_j\) be the component meeting \(E_i\) at \(p\) and \(N_j\)
	its multiplicity (cf.~\cite[\S10, (10.7)]{blanco}).
	In local coordinates with \(E_i=\{x'=0\}\) and \(D_j=\{y'=0\}\),
	the equation \((x')^{N_i}(y')^{N_j}=t\) shows that a positive turn in
	\(y'\) multiplies \(x'\) by \(e^{-2\pi\mathrm i N_j/N_i}\).
	Hence \(s_{i,p}\equiv-N_j\pmod{N_i}\).
	Since \(i\in I(a)\), the numerical criterion in
	\cite[proof of Lemma~17.1]{blanco} gives
	\(\lambda^{s_{i,p}}\ne1\) for all three punctures.
	
	Retract \(P_i\) onto the bouquet of \(L_0\) and \(L_1\) and lift
	the retraction to the cover. In the lifted graph, let \(L_{0,k},L_{1,k}\)
	be the lifts of \(L_0,L_1\), respectively, starting on sheet \(k\).
	Since \(\lambda^{N_i}=1\), the assignments
	\[
	\eta_\lambda(L_{0,k})=\lambda^k,\qquad \eta_\lambda(L_{1,k})=0
	\]
	define a cellular \(1\)-cochain. It is a cocycle since the graph has
	no \(2\)-cells. As \(\bar h'_i\) increases the sheet index by one,
	\((\bar h'_i)^*\eta_\lambda=\lambda\eta_\lambda\). Hence
	\([\eta_\lambda]\) vanishes on every homology eigenspace with
	eigenvalue different from \(\lambda\).
	
	The lift of \(L_0L_1L_0^{-1}L_1^{-1}\) starting on sheet \(0\)
	has cellular chain \(L_{0,0}+L_{1,s_{i,0}}-L_{0,s_{i,1}}-L_{1,0}\). Thus
	\[
	\bigl\langle[\eta_\lambda],P_\lambda[\delta_i(t)]\bigr\rangle
	=\bigl\langle[\eta_\lambda],[\delta_i(t)]\bigr\rangle
	=1-\lambda^{s_{i,1}}\ne0.
	\]
	In particular, \(P_\lambda[\delta_i(t)]\ne0\). Since the local
	\(\lambda\)-eigenspaces are one-dimensional
	\cite[Proposition~14.1 and proof of Proposition~14.2]{blanco},
	\([\eta_\lambda]\) and \(P_\lambda[\delta_i(t)]\) generate the
	respective eigenspaces in cohomology and homology.
	
	\subsubsection{Linear independence.}
	By nonresonance and Mayer--Vietoris
	(cf.~\cite[proof of Theorem~17.3]{blanco}),
	the inclusions induce an injection
	\[
	\bigoplus_{i\in I(a)}H^{(i)}_\lambda
	\xrightarrow{\ \sum_i(j_i)_*\ } H_\lambda.
	\]
	Hence the \(\gamma_i\) are linearly independent in \(H_\lambda\),
	and the \(\delta_i\) are linearly independent in \(H\) by projection.
	Since \(\dim H_\lambda=m(a)=|I(a)|\) by \S\ref{sec:dimensions},
	the \(\gamma_i\) form a basis of \(H_\lambda\).
	
	\subs{\bf Period coefficients and truncation}\label{sec:periods}
	
	As in \S\ref{sec:dimensions}, we write \([t^{a-1}]\) for coefficient
	extraction in the period expansion. Similarly, \([u^k]\) and \([z^k]\)
	extract the coefficients of \(u^k\) and \(z^k\) in the respective
	Taylor expansions at zero, with the other variables fixed and the
	coefficients taken to be zero for \(k<0\).
	
	For \(h\in\mathbb C\{x,y\}\), the functional \(C_a(-,h)\in \mathcal P_a\) vanishes
	on all eigenspaces of \(h_*\) other than \(H_\lambda\) by
	\S\ref{sec:dimensions}. Thus \(C_a(\delta_i,h)=C_a(\gamma_i,h)\),
	and it suffices to compute
	\[
	M_a=\bigl(C_a(\gamma_i,x^r y^s)\bigr)_{i\in I(a),\,r,s\ge0}
	=\bigl(C_a(\delta_i,x^r y^s)\bigr)_{i\in I(a),\,r,s\ge0}.
	\]
	
	To extract the coefficient of \(t^{a-1}\) in \eqref{eq:pullback},
	fix \(z\). By the formula for \(g_{i,h}\) and \(t=u^{N_i}F_i(u,z)\),
	we have
	\[
	g_{i,h}(t,z)\,dt=-\widehat n_i h_i^{\mathrm{pb}}(u,z)u^{k_i}\,du.
	\]
	Multiply both sides by \(t^{-a}\) and take the residue at \(u=0\).
	Indeed, the term \(t^{a-1}\) gives
	\[
	t^{a-1}t^{-a}\,dt=\frac{dt}{t}
	=N_i\frac{du}{u}+\frac{\partial_u F_i(u,z)}{F_i(u,z)}\,du,
	\]
	whose residue is \(N_i\) since \(F_i(0,z)\ne0\).
	For \(\theta\ne a\), the term \(t^{\theta-1}\) gives
	\(d(t^{\theta-a})/(\theta-a)\), an exact differential with zero residue. Here \(t^{\theta-a}\) is meromorphic
	in \(u\) because \(g_{i,h}\) has a Puiseux expansion in \(t^{1/N_i}\)
	and \(N_i a\in\mathbb Z\).
	
	Substituting \(t^{-a}=u^{-N_i a}F_i(u,z)^{-a}\) with
	\(F_i(u,z(r))^{-a}=A(u,r)^{-N_i a}\)
	and using \(\nu_i=N_i a-k_i-1\), we obtain
	\[
	\begin{aligned}
		N_i[t^{a-1}]g_{i,h}(t,z)
		&=\operatorname{Res}_{u=0}t^{-a}g_{i,h}(t,z)\,dt\\
		&=-\widehat n_i\operatorname{Res}_{u=0}
		h_i^{\mathrm{pb}}(u,z)F_i(u,z)^{-a}u^{-\nu_i-1}\,du\\
		&=-\widehat n_i[u^{\nu_i}]\bigl(h_i^{\mathrm{pb}}(u,z)F_i(u,z)^{-a}\bigr).
	\end{aligned}
	\]
	The expansion converges uniformly along the compact contour
	\(\widetilde{\mathcal C}_i\) for sufficiently small \(|t|>0\), since
	\(F_i(0,z)\) is nonzero there. Dividing by \(N_i\) and integrating
	over \(\widetilde{\mathcal C}_i\) gives
	\begin{equation}\label{eq:coefficient}
		C_a(\gamma_i,h)=-\frac{\widehat n_i}{N_i}
		\int_{\widetilde{\mathcal C}_i}[u^{\nu_i}]
		\bigl(h_i^{\mathrm{pb}}(u,z)F_i(u,z)^{-a}\bigr)\,dz.
	\end{equation}
	
	Every term of \(\phi_i(u)\) has exponent \(j/e_i\ge n/e_i=\widehat n_i\).
	Since \(m_i>\widehat n_i\), \eqref{eq:chart} gives
	\(\operatorname{ord}_u x=\widehat n_i\) and \(\operatorname{ord}_u y\ge \widehat n_i\).
	For \(h=x^r y^s\), the term $h_i^{\mathrm{pb}}(u,z)F_i(u,z)^{-a}$ thus has
	\(u\)-order at least \(\widehat n_i(r+s)\), since \(F_i^{-a}\) has
	nonnegative \(u\)-order along \(\widetilde{\mathcal C}_i\).
	Consequently, this entry \(C_a(\gamma_i,h)\) vanishes whenever \(\widehat n_i(r+s)>\nu_i\).
	In particular, rows with \(\nu_i<0\) vanish. Thus only columns with
	\(r+s\le D_{\max}(a)\) are needed, where
	\[
	D_{\max}(a)=\max\bigl(\{0\}\cup
	\{\lfloor\nu_i/\widehat n_i\rfloor:i\in I(a)\}\bigr).
	\]
	
	A single positive integer bounds the Puiseux exponents needed for
	all entries of \(M_a\). Take
	\[
	J_a=\max\bigl(\{\beta_g\}\cup
	\{\beta_i+e_i\nu_i:i\in I(a)\}\bigr).
	\]
	Indeed, put \(u=\sigma^{e_i}\) in \eqref{eq:chart}. Each factor
	\(y-Y(\zeta\sigma)\), \(\zeta^n=1\), has \(\sigma\)-order
	\(r_\zeta\le\beta_i\). After we factor out \(\sigma^{r_\zeta}\),
	each term with \(j>J_a\) has order \(j-r_\zeta>e_i\nu_i\).
	It cannot affect \(F_i\) through degree \(\nu_i\) in \(u\).
	Since \(h_i^{\mathrm{pb}}\) uses only \(c_j^{\mathrm P}\) with \(j<\beta_i\),
	\eqref{eq:coefficient} is unchanged by truncating \(Y\) at \(J_a\).
	
	\subs{\bf A formula for the matrix entries}\label{sec:entry}
	
	Fix a row \(i\) with \(\nu_i\ge0\) and a column \(h=x^r y^s\).
	Write \(d=n_i\), \(e=e_i\), \(c=c_{\beta_i}^{\mathrm P}\),
	\(\nu=\nu_i\) and \(\Delta=F_i(u,z)-F_i(0,z)\).
	Since \(u\) divides \(\Delta\), the binomial expansion gives
	\[
	\begin{aligned}
		[u^\nu](h_i^{\mathrm{pb}} F_i^{-a})&=F_i(0,z)^{-a-\nu}Q(z),\\
		Q(z)&=\sum_{k=0}^{\nu}\binom{-a}{k}F_i(0,z)^{\nu-k}
		[u^\nu](h_i^{\mathrm{pb}}\Delta^k).
	\end{aligned}
	\]
	Let \(l_0\) be the unique integer in \(\{0,\ldots,d-1\}\) satisfying
	\(m_i l_0\equiv\nu\pmod d\). For \(l\ge0\), define
	\(Q_l:=[z^{l_0+dl}]Q(z)\). Invariance of \(h_i^{\mathrm{pb}}\) and \(F_i\) under
	\((u,z)\mapsto(\zeta u,\zeta^{-m_i}z)\) for \(\zeta^d=1\) implies that
	only these powers of \(z\) occur, so
	\[
	Q(z)=z^{l_0}\sum_{l\ge0}Q_l z^{dl}.
	\]
	
	Put \(U=(l_0+1)/d\), \(V=1-e(a+\nu)\), and
	\(\alpha=2^{1/d}z(0)\), so that \(\alpha^d=c^d\).
	Continue the powers of \(v\) and \(1-v\) from their positive values
	at \(v=1/2\). By \eqref{eq:Fzero}, along \(\widetilde{\mathcal C}_i\) we then have
	\[
	z=\alpha v^{1/d},\qquad dz=\frac{\alpha}{d}v^{1/d-1}\,dv,\qquad
	F_i(0,z)=F_i(0,0)(1-v)^e.
	\]
	Set \(K_i=\alpha^{l_0+1}F_i(0,0)^{-a-\nu}/d\),
	with the branch induced by \eqref{eq:coefficient}. Since
	\(\widetilde{\mathcal C}_i\) projects onto \(\mathcal C_i\) under \(v=(z/c)^d\),
	\begin{equation}\label{Poch}
		\begin{aligned}
			\mathcal I_l
			&:= \int_{\widetilde{\mathcal C}_i}
			z^{l_0+dl}F_i(0,z)^{-a-\nu}\,dz\\
			&= K_i c^{dl}\int_{\mathcal C_i}v^{U+l-1}(1-v)^{V-1}\,dv\\
			&= K_i c^{dl}(e^{2\pi\mathrm i U}-1)(1-e^{2\pi\mathrm i V})
			B(U+l,V),
		\end{aligned}
	\end{equation}
	where \(B(x,y)=\Gamma(x)\Gamma(y)/\Gamma(x+y)\).
	The last equality follows by shrinking the Pochhammer loops in the
	convergent range and then by analytic continuation.
	
	Since \(d\mid \widehat n_i\) and \(\bar\beta_i a\notin\mathbb Z\), we have
	\(m_i(l_0+1)\equiv N_i a\not\equiv0\pmod d\), so \(0<U<1\).
	Also \(dV=d-e_{i-1}(a+\nu)\notin\mathbb Z\), whence
	\(V,U+V\notin\mathbb Z\). Thus \(\mathcal I_0\ne0\) by the formula
	above. Using \(B(x+1,y)=xB(x,y)/(x+y)\) in \eqref{eq:coefficient} gives
	\[
	(M_a)_{i,h}
	=-\frac{\widehat n_i}{N_i}\sum_{l\ge0}Q_l\mathcal I_l
	=-\frac{\widehat n_i\mathcal I_0}{N_i}\sum_{l\ge0}Q_l c^{dl}
	\prod_{j=0}^{l-1}\frac{U+j}{U+V+j}.
	\]
	Each entry depends only on the coefficients \(c_j^{\mathrm P}\) with \(j\le J_a\),
	where \(J_a\le M\) since \(\beta_i+e_i\nu_i=e_iN_i a-n<M\).
	
	\subs{\bf Proof of the Main Theorem}\label{sec:rank}
	By \eqref{eq:dimensions}, evaluation on the basis of \(H_\lambda\)
	from \S\ref{sec:cycles} and the truncation in \S\ref{sec:periods} give
	\(\rho_f(a)=\dim \mathcal P_a=\operatorname{rank}M_a\).
	By \S\ref{sec:entry}, dividing each row with \(\nu_i\ge0\) by
	\(-\widehat n_i\mathcal I_0/N_i\) preserves the rank. We conclude the proof
	since all entries of the resulting matrix are polynomial in the
	coordinates of \(\mathcal W_M\).
	
	\hfill$\Box$

	\subs{\bf Maximum matchings and the generic rank}\label{sec:matching}
	
	We now give a combinatorial formula for \(r(a)\) in terms of the Puiseux characteristic.
	
	Fix \(a\in\mathbb Q\cap(0,1)\). Put
	\(I_+(a)=\{i\in I(a):\nu_i\ge0\}\) and
	\(D_i=e_i\nu_i=e_iN_i a-n-\beta_i\).
	Let \(G_a\) be the bipartite graph with left vertices \(i\in I_+(a)\)
	and right vertices \(C=(r,q)\in\mathbb Z_{\ge0}^2\) with \(r+q<\vert I_+(a)\vert\).
	Put \(B_i(C)=\lfloor q/\widehat n_i\rfloor\). Join \(i\) to \(C\) if
	\[
	w_i(C):=nr+q\beta_1+
	\sum_{l=1}^{i-1}B_l(C)(\beta_{l+1}-\beta_l)\le D_i.
	\]
	
	\begin{theorem}\label{thm:matching}
		\emergencystretch=1em
		The generic rank \(r(a)\) is the maximum size of a matching in \(G_a\), denoted by \(\mathrm{Match}(G_a)\).
		In particular, Yano's conjecture holds for the given Puiseux characteristic
		if and only if, for every \(a\), each subset of \(I_+(a)\) has at least
		as many neighbours as elements.
	\end{theorem}
	
	\begin{proof}
		The second assertion follows from the first by \eqref{eq:generic}
		and Hall's theorem, since \(\rho_{\mathrm{Yano}}(a)=\vert I_+(a)\vert\).
		We may assume \(\vert I_+(a)\vert>0\) by \S\ref{sec:periods}. Otherwise the generic period matrix \(M_a\) is zero.
		
		\smallskip\noindent
		\emph{Choice of columns.}
		Set \(\widehat n_0=1\). For \(q<\vert I_+(a)\vert\le g<n\), write
		\(q=\sum_{l=1}^g t_l\widehat n_{l-1}\) uniquely with \(0\le t_l<n_l\).
		We regard the Puiseux coefficients
		\(c_j^{\mathrm P}\), \(n<j\le M\), as coordinate functions on \(\mathcal W_M\).
		For \(1\le l\le g\), let
		\[
		H_{l-1}(x,y)=
		\prod_{\zeta^{\widehat n_{l-1}}=1}
		\left(y-\sum_{\substack{n<j<\beta_l\\ e_{l-1}\mid j}}
		c_j^{\mathrm P}\zeta^{j/e_{l-1}}x^{j/n}\right).
		\]
		Its roots are the \(\widehat n_{l-1}\) distinct conjugates of the
		truncation of \(Y\) strictly before \(\beta_l\).
		For $C = (r,q) \in \mathbb Z_{\geq 0}^2, r+q < \vert I_+(a)\vert$, write $
		h_C=x^r\prod_{l=1}^g H_{l-1}^{t_l} $.
		The unique monomial term of lowest
		total degree in \(h_C\) is \(x^ry^q\). Thus the images of the \(h_C\)
		form a basis of \(\mathbb C\{x,y\}/(x,y)^{\vert I_+(a)\vert}\).
		
		Write \(v_i(h)=\operatorname{ord}_u h_i^{\mathrm{pb}}\) in
		\eqref{eq:chart}, with \(z\) indeterminate.
		By \cite[Lemma~2.1, (2)--(4)]{zhang}
		applied to the maximal contact elements \(H_{l-1}\)
		(cf.~\cite[\S2.4]{blanco-roots}), we have
		\[
		e_i v_i(H_{l-1})=
		\begin{cases}
			\bar\beta_l & l\le i,\\
			e_iN_i/e_{l-1} & l>i.
		\end{cases}
		\]
		In Zhang's notation, \(y=H_0\), \(F_{l-1}=H_{l-1}\) for \(l\ge2\),
		\(d_i=e_i\) and \(Q_i=e_iN_i=e_{i-1}\bar\beta_i\).
		
		For \(j<\min\{i,l\}\), the factors first differing at \(\beta_j\)
		have leading coefficients \(c_{\beta_j}^{\mathrm P}(1-\xi)\), where each
		nontrivial \(n_j\)-th root of unity \(\xi\) occurs \(e_j/e_{l-1}\) times. Since \(\prod_{\xi^{n_j}=1,\,\xi\ne1}(1-\xi)=n_j\),
		the product defining \(H_{l-1}\) gives
		\begin{equation}\label{prod_formula}
			[u^{v_i(H_{l-1})}](H_{l-1})_i^{\mathrm{pb}}
			=\left[\prod_{1\le j<\min\{i,l\}}
			\bigl(n_j(c_{\beta_j}^{\mathrm P})^{n_j-1}\bigr)^{e_j/e_{l-1}}\right]
			\begin{cases}
				c_{\beta_l}^{\mathrm P} & l<i,\\
				z & l=i,\\
				\bigl(z^{n_i}-(c_{\beta_i}^{\mathrm P})^{n_i}\bigr)^{e_i/e_{l-1}} & l>i.
			\end{cases}
		\end{equation}
		Since \(B_i(C)=\sum_{l>i}t_l e_i/e_{l-1}\), we obtain
		\[
		e_i v_i(h_C)=nr+\sum_{l=1}^i t_l\bar\beta_l+B_i(C)N_i=w_i(C),
		\]
		where the last equality follows from \(B_0(C)=q\),
		\(B_{l-1}(C)=t_l+n_lB_l(C)\) and
		\(\bar\beta_{l+1}-N_l=\beta_{l+1}-\beta_l\).
		
		By \eqref{eq:coefficient}, \(C_a(\gamma_i,h_C)=0\) unless
		\(i\) and \(C\) are joined in \(G_a\). For \(i\in I_+(a)\) with
		\(D_i<n\vert I_+(a)\vert\), we also have \(C_a(\gamma_i,h)=0\)
		for every \(h\in(x,y)^{\vert I_+(a)\vert}\) by \S\ref{sec:periods}.
		Since the \(h_C\) form a basis modulo this ideal, the rank of the
		submatrix of \(M_a\) consisting of the rows indexed by
		\(I_+'(a) := \{i\in I_+(a) \mid D_i<n\vert I_+(a)\vert\}\) equals the rank of
		\[
		C_a' := \bigl(C_a(\gamma_i,h_C)\bigr)_{\substack{
				i\in I_+'(a)\\
				C=(r,q)\in\mathbb Z_{\ge0}^2,\ r+q<\vert I_+(a)\vert
		}}.
		\]
		By the expansion of determinants, any nonzero minor of \(C_a'\) gives a
		matching of the same size as the minor. Thus the maximum matching
		using only the left vertices in $I_+'(a)$
		has size at least the rank of this submatrix.
		
		The left vertices in \(I_+(a)\setminus I_+'(a)\) and the right
		vertices \((0,0),\ldots,(\vert I_+(a)\vert-1,0)\) form a complete
		bipartite subgraph, since \(w_i(r,0)=nr<D_i\).
		There are \(\vert I_+(a)\vert\) of these right vertices, and a
		matching on \(I_+'(a)\) uses at most \(\vert I_+'(a)\vert\) of them.
		Thus we can extend a maximum matching on \(I_+'(a)\) by matching
		every vertex in \(I_+(a)\setminus I_+'(a)\) to a distinct unused
		right vertex. This adds one edge for each row added to the
		submatrix of \(M_a\), while the rank increases by at most one per row. By \S\ref{sec:periods}, the rows indexed by
		\(I(a)\setminus I_+(a)\) are zero, so the rows indexed by
		\(I_+(a)\) already give the full rank of \(M_a\).
		Hence the extended matching has size at least \(r(a)\), that is,
		\begin{displaymath}
			r(a) \leq \mathrm{Match}(G_a).
		\end{displaymath}

		\smallskip\noindent
		\emph{Leading monomials.}
		Fix the characteristic coefficients \(c_{\beta_l}^{\mathrm P}\),
		as well as the lifts and branches at \(u=0\). By \S\ref{sec:entry},
		the entries \(C_a(\gamma_i,h_C)\) are polynomials in the remaining
		free Puiseux coefficients. Use the lexicographic order on monomials
		in these coefficients, with \(c_j^{\mathrm P}>c_k^{\mathrm P}\)
		whenever \(j>k\).
		
		For every \(1\le i\le g\) and every right vertex \(C\), put
		\(\Delta_i(C)=\beta_i+D_i-w_i(C)\). For each edge \((i,C)\) we claim that
		\begin{equation}\label{LM}
			\operatorname{LM}\bigl(C_a(\gamma_i,h_C)\bigr)=
			\begin{cases}
				1 & \text{if } \Delta_i(C)=\beta_i,\\
				c_{\Delta_i(C)}^{\mathrm P} & \text{if } \Delta_i(C)>\beta_i.
			\end{cases}
		\end{equation}
		
		Write \(e=e_i\), \(d=n_i\), \(c=c_{\beta_i}^{\mathrm P}\),
		\(B=B_i(C)\), and \(J=\Delta_i(C)\).
		By \eqref{prod_formula}, the first nonzero \(u\)-coefficient of
		\((h_C)_i^{\mathrm{pb}}\) is a nonzero constant times
		\(z^{t_i}(z^d-c^d)^B\). Multiplying it by \(F_i(0,z)^{-a}\)
		and using \eqref{eq:Fzero}, we find that the first nonzero
		\(u\)-coefficient of \((h_C)_i^{\mathrm{pb}}F_i^{-a}\) is a nonzero
		constant times $
		z^{t_i}(z^d-c^d)^{B-ea}$. 
		This coefficient occurs at \(u^{v_i(h_C)}\). If
		\(\nu_i=v_i(h_C)\), it is exactly the coefficient we integrate
		in \eqref{eq:coefficient}.

		Suppose \(\nu_i>v_i(h_C)\).
		Then \(J=\beta_i+e_i(\nu_i-v_i(h_C))\) satisfies
		\(\beta_i<J\le J_a\le M\) and \(e_i\mid J\).
		Thus \(c_J^{\mathrm P}\) is a free coordinate on \(\mathcal W_M\),
		since every later \(e_l\) divides \(e_i\) and no later
		characteristic exponent is divisible by \(e_i\). In the chart \eqref{eq:chart},
		the factors of the pullback of \(f\) are
		\[
		\phi_i(u)+u^{m_i}z-\sum_{k>n}c_k^{\mathrm P}\zeta^k u^{k/e},
		\qquad \zeta^n=1.
		\]
		The factors of the pullback of \(H_{l-1}\) are
		\[
		\phi_i(u)+u^{m_i}z-
		\sum_{\substack{n<k<\beta_l\\ e_{l-1}\mid k}}
		c_k^{\mathrm P}\zeta^{k/e_{l-1}}u^{k/e},
		\qquad \zeta^{\widehat n_{l-1}}=1.
		\]
		All these factors have \(u\)-order at most \(m_i=\beta_i/e\),
		because the term \(u^{m_i}z\) cannot cancel. For \(k\ge J>\beta_i\),
		the coefficient \(c_k^{\mathrm P}\) does not occur in \(\phi_i(u)\).
		Thus, after removing the lowest power of \(u\) from each factor,
		each term containing \(c_k^{\mathrm P}\) has degree at least
		\((k-\beta_i)/e\). To determine \(\operatorname{LM}(C_a(\gamma_i,h_C))\), we need the
		coefficient of \(u^{\nu_i}\) in \((h_C)_i^{\mathrm{pb}}F_i^{-a}\),
		which is \((J-\beta_i)/e\) degrees above the first nonzero coefficient.
		Hence no \(c_k^{\mathrm P}\) with \(k>J\) contributes. To obtain
		a term containing \(c_J^{\mathrm P}\), we must take it from one
		factor of order \(\beta_i/e\) and take the leading term of every
		other factor.
		
		Choose \(1\le j\le d\) with \(m_i j\equiv J/e\pmod d\). For
		\(\zeta^{e_{i-1}}=1\), set \(\xi=\zeta^{\beta_i}\), so that
		\(\zeta^J=\xi^j\). The factor \(y(u,z)-Y(\zeta u^{1/e})\) of the
		pullback of \(f\) starts with \((z-c\xi)u^{\beta_i/e}\), and its
		term containing \(c_J^{\mathrm P}\) is
		\(-c_J^{\mathrm P}\xi^j u^{J/e}\).
		
		As \(\zeta\) runs through the \(e_{i-1}\)-th roots of unity,
		each value of \(\xi=\zeta^{\beta_i}\) occurs exactly \(e\) times.
		Thus each \(\xi\) gives \(e\) factors in the pullback of \(f\).
		In the pullback of \(h_C\), only the truncations with \(\beta_l>J\)
		retain \(c_J^{\mathrm P}\). For each \(\xi\), they contribute
		\(B'=\sum_{l>i,\,\beta_l>J}t_l e/e_{l-1}\) factors with the same
		leading term and the same \(c_J^{\mathrm P}\)-term.
		
		By the degree calculation above, the coefficient of \(c_J^{\mathrm P}\)
		in \([u^{\nu_i}]\bigl((h_C)_i^{\mathrm{pb}}F_i^{-a}\bigr)\) is obtained
		by replacing the leading term of one factor in the pullback of \(f\)
		or of \(H_{l-1}\) by its \(c_J^{\mathrm P}\)-term, and keeping the
		leading terms of all other factors. For each \(\xi^d=1\), there are
		\(e\) such factors in the pullback of \(f\) and \(B'\) in the
		pullback of \(h_C\). The linear term of \(F_i^{-a}\) contributes \(-ae\), while the
		linear term of \((h_C)_i^{\mathrm{pb}}\) contributes \(B'\). So
		\[
		\begin{aligned}
			[c_J^{\mathrm P}][u^{\nu_i}]
			\bigl((h_C)_i^{\mathrm{pb}}F_i^{-a}\bigr)  & =
			[u^{v_i(h_C)}]\bigl((h_C)_i^{\mathrm{pb}}F_i^{-a}\bigr)
			\left((-a)e+B'\right)
			\sum_{\xi^d=1}\frac{-\xi^j}{z-c\xi}\\
			& =
			[u^{v_i(h_C)}]\bigl((h_C)_i^{\mathrm{pb}}F_i^{-a}\bigr)
			(ea-B')\,\frac{dc^{d-j}z^{j-1}}{z^d-c^d}.
		\end{aligned}
		\]

		Apply \eqref{Poch} with \(U=(t_i+j)/d\) and \(V=B-ea\).
		For \(J=\beta_i\), take \(j=1\) and replace \(V\) by \(V+1\).
		The congruence \(m_i(t_i+j)\equiv N_i a\not\equiv0\pmod d\)
		shows that \(U\notin\mathbb Z\), while \(dea\notin\mathbb Z\)
		shows that \(V,U+V\notin\mathbb Z\).
		Thus the integral is nonzero in either case.
		
		\smallskip\noindent
		\emph{Nonvanishing of minors.}
		Take the square submatrix of $(C_a(\gamma_i,h_C))$ on the rows $I_0 \subset I_+(a)$ and columns $I_1$ of a maximum
		matching in \(G_a\). If two distinct terms in the determinant expansion attain the
		same largest leading monomial, each is a product of
		\(\mathrm{Match}(G_a)\) nonzero entries of
		this submatrix, one from each row and each column. Thus they give two distinct maximum matchings from $I_0$ to $I_1$.
		Remove the edges common to the two matchings and choose an alternating circuit among the remaining edges.
		
		Let \(j\) be the largest row index on this circuit.
		Among the columns of \(I_1\) on this circuit that maximize
		\(\Delta_j\), choose \(C\) with the smallest \(q(C)\), where
		\(q(C)\) is the second coordinate of the column label \(C=(r,q)\).
		
		For any edge \((i,D)\) on the circuit with \(i<j\), we have
		\(B_l(D)/e_l\le B_i(D)/e_i\le D_i/(e_iN_i)<a\) for \(i\le l<j\).
		Hence
		\[
		\Delta_{l+1}(D)-\Delta_l(D)
		=(e_l a-B_l(D))(\beta_{l+1}-\beta_l)>0,
		\]
		so \(\Delta_i(D)<\Delta_j(D)\le\Delta_j(C)\).
		
		We claim that both matchings pair row \(j\) with \(C\).
		If one of the matching pairs \(j\) with a column having smaller
		\(\Delta_j\), match \(j\) to \(C\) instead and match the remaining
		vertices along the circuit. This introduces \(c_{\Delta_j(C)}^{\mathrm P}\),
		which no earlier row on the circuit can contribute, and so increases
		the leading monomial.
		
		Suppose one of the matchings pairs \(j\) with a column \(D\ne C\)
		such that \(\Delta_j(D)=\Delta_j(C)\). Let \(i<j\) be the row
		matched to \(C\) in that matching. By the choice of \(C\),
		\(q(D)>q(C)\). We have \(B_l(D)\ge B_l(C)\) for all \(l\),
		with strict inequality at \(l=j-1\), since \(w_j(D)=w_j(C)\) and
		the pair \((w_j,B_{j-1})\) determines \(q\)
		(recover \(t_{j-1},\ldots,t_1\) from \(w_j-B_{j-1}\bar\beta_j\)
		by successive reduction modulo \(e_{j-2},\ldots,e_0\)).
		So
		\[
		\Delta_i(D)=\Delta_i(C)+
		\sum_{l=i}^{j-1}\bigl(B_l(D)-B_l(C)\bigr)(\beta_{l+1}-\beta_l)
		>\Delta_i(C)\ge\beta_i.
		\] Thus we can replace
		\((j,D)\) and \((i,C)\) by \((j,C)\) and \((i,D)\).
		This leaves the leading monomial in row \(j\) unchanged and
		increases it in row \(i\), contradicting maximality.
		Hence both matchings pair \(j\) with \(C\), contrary to the fact
		that they use different edges at \(j\) on the circuit.
		
		The largest leading monomial therefore survives in the determinant,
		so this minor is nonzero and \(r(a)\ge\mathrm{Match}(G_a)\).
	\end{proof}

	\subs{\bf Examples}\label{sec:example}
	
	\begin{example}[Characteristic \((20,24,39)\)]\label{ex:base}
		Consider the irreducible plane curve germ
		\[
		f(x,y)=(y^5-x^6)^4-x^{27}.
		\]
		Taking \(y^5-x^6=x^{27/4}\) gives the Puiseux root
		\(y=x^{6/5}(1+x^{3/4})^{1/5}\). Putting \(x=s^{20}\), we obtain
		\[
		Y(s)=s^{24}(1+s^{15})^{1/5}
		=s^{24}+\tfrac15s^{39}-\tfrac{2}{25}s^{54}+O(s^{69}).
		\]
		The successive gcds are \(20,\gcd(20,24)=4,\gcd(4,39)=1\).
		Thus the parametrization is primitive with characteristic \((20,24,39)\).
		
		Put \(a=7/60\). We have \((e_0,e_1,e_2)=(20,4,1)\) and
		\(\bar\beta_2=5\cdot24+39-24=135\). The data are
		\[
		\begin{array}{c|rrrrrr|rrrr}
			i & n_i & \widehat n_i & m_i & \bar\beta_i & N_i & k_i+1
			& N_i a & \bar\beta_i a & e_{i-1}a & \nu_i\\ \hline
			1 & 5 & 5 & 6 & 24 & 120 & 11 & 14 & 14/5 & 7/3 & 3\\
			2 & 4 & 20 & 39 & 135 & 540 & 59 & 63 & 63/4 & 7/15 & 4
		\end{array}.
		\]
		Thus \(I(a)=\{1,2\}\) and \(m(a)=2\). In the list
		\cite[(17.4)]{blanco}, both indices contribute \(a\), since
		\(0\le\nu_i<N_i\) for \(i=1,2\) and
		\[
		\frac{k_1+1+\nu_1}{N_1}=\frac{14}{120}
		=\frac{7}{60}=\frac{63}{540}=\frac{k_2+1+\nu_2}{N_2}.
		\]
		For \(a+1=67/60\), we would need \(\nu=3+120=123\)
		for \(i=1\) or \(\nu=4+540=544\) for \(i=2\). Both values violate
		\(\nu<N_i\). Counting both occurrences of \(a\) as in
		\cite[(11.2)--(11.3)]{blanco}, we obtain the predicted multiplicities
		\[
		\rho_{\mathrm{Yano}}(7/60)=2,\qquad
		\rho_{\mathrm{Yano}}(67/60)=0.
		\]
		
		By \cite[(1.5.2)]{saito}, the first two spectral numbers, counted
		with multiplicity, satisfy \(\alpha_1^{\mathrm{sp}}=11/120<a=7/60<16/120=\alpha_2^{\mathrm{sp}}\).
		They are unchanged in any \(\mu\)-constant deformation
		\cite[\S5.3]{vanStraten}. With the \(V\)-filtration indexed by
		\(\partial_t t\), the coefficient of \(t^{a-1}\) vanishes on
		\(V^{>a}H''_f\). Since \(\partial_t^{-1}H''_f\subset V^{>1}H''_f\),
		\eqref{eq:dimensions} and \cite[(1.7.1)]{saitoD} give
		\[
		\rho_f(a)=\dim \mathcal P_a\le\dim\bigl(H''_f/V^{>a}H''_f\bigr)
		=\#\{j:\alpha_j^{\mathrm{sp}}\le a\}=1,
		\]
		contradicting Yano's prediction of multiplicity \(2\).
		For \(Y(s)=s^{24}+s^{36}+s^{39}\), the formula in \S\ref{sec:entry}
		gives \(C_a(\gamma_1,1)\ne0\), hence \(r(a)=1\).
		Theorem~\ref{thm:matching} gives the same result since
		\(D_1=12\) and \(D_2=4\) are both less than \(n=20\), leaving
		\((0,0)\) as the only neighbour of each vertex in \(I_+(a)=\{1,2\}\).
		Thus \(7/60\) and \(67/60\) both have generic multiplicity \(1\)
		by \eqref{eq:generic}.

	\end{example}
	
	\begin{example}[Unbounded error in the predicted multiplicities]\label{ex:unbounded}
		For every \(g\ge2\), we construct a branch with \(g\) Puiseux pairs
		and a number \(a\in(0,1)\) for which Yano predicts multiplicities
		\((g,0)\) at \(a\) and \(a+1\),
		whereas the generic multiplicities are \((1,g-1)\).
		
		Start with the parametrization used at the end of Example~\ref{ex:base},
		\[
		x=s^{20},\qquad y=Y(s)=s^{24}+s^{36}+s^{39}.
		\]
		This branch has the same Puiseux characteristic \((20,24,39)\)
		as the curve \((y^5-x^6)^4-x^{27}=0\).
		Set \(D=60\) and \(a=7/D\). Given a branch \(x=s^n\), \(y=Y(s)\)
		of characteristic \((\beta_0,\ldots,\beta_g)\), put \(p=D+1\) and set
		\[
		x=s^{pn},\qquad y=Y'(s)=Y(s^p)+s^{p\beta_g+D},\qquad
		D'=pD,\qquad a'=\frac7{D'}=\frac ap.
		\]
		The new characteristic is
		\[
		(\beta'_0,\ldots,\beta'_{g+1})
		=(p\beta_0,\ldots,p\beta_g,p\beta_g+D).
		\]
		Indeed, \(e'_i=pe_i\) for \(0\le i\le g\), so \(e'_g=p\) and \(e'_{g+1}=\gcd(p,D)=1\). Thus each step adds one Puiseux pair. We use primes to denote the corresponding quantities for \(Y'\).
		
		We claim that at every stage
		\[
		I(a)=\{1,\ldots,g\},\qquad
		0<\nu_i<\widehat n_i\quad(1\le i\le g).
		\]
		This holds for \(g=2\) by Example~\ref{ex:base}. For the induction
		step, assume the claim holds for \(g\). For \(i\le g\), the numbers
		\(e_{i-1},\bar\beta_i,N_i\) are multiplied by \(p\), while
		\(\widehat n_i,k_i\) are unchanged. Since \(a'=a/p\), the induction hypothesis gives
		\[
		N'_i a'=N_i a\in\mathbb Z,\qquad
		\bar\beta'_i a'=\bar\beta_i a\notin\mathbb Z,\qquad
		e'_{i-1}a'=e_{i-1}a\notin\mathbb Z.
		\]
		Thus \(i\in I(a')\) and \(\nu'_i=N'_i a'-(k'_i+1)=\nu_i\).
		For the new index, \(n'_{g+1}=p\) and
		\(\bar\beta'_{g+1}=pN_g+D\).
		Since \(N_ga\in\mathbb Z\) by the induction hypothesis,
		\(Da=7\) and \(p\ge61\), we have
		\[
		N'_{g+1}a'=pN_ga+7\in\mathbb Z,\qquad
		\bar\beta'_{g+1}a'=N_ga+\frac7p\notin\mathbb Z,\qquad
		e'_g a'=a\notin\mathbb Z.
		\]
		Thus \(g+1\in I(a')\). Since \(e_g=e'_{g+1}=1\), we have
		$k_g+1=\beta_g+n$ and 
		\(k'_{g+1}+1=p\beta_g+D+pn=p(k_g+1)+D\). Hence
		\[
		\nu'_{g+1}=N'_{g+1}a'-(k'_{g+1}+1)
		=p\nu_g+7-D=p(\nu_g-1)+8,
		\]
		where the last equality uses \(p=D+1\).
		Since \(p\ge61\) and \(1\le\nu_g<\widehat n_g\) by induction, we obtain
		\[
		8\le\nu'_{g+1}<p\nu_g<p\widehat n_g=\widehat n'_{g+1}.
		\]
		This completes the induction.
		
		Hence \(I_+(a)=I(a)=\{1,\ldots,g\}\), so Yano's formula predicts multiplicities \((g,0)\) at \(a\) and \(a+1\).
		Since \(\nu_i<\widehat n_i\) for every \(i\), only the
		column \(h=1\) of \(M_a\) can be nonzero by \S\ref{sec:periods}, i.e. $r(a)\le 1$.

		For every \(i\in I_+(a)\) and every right vertex \(C=(r,q)\ne(0,0)\), we have
		$$
		w_i(0,0)=0<D_i=e_i\nu_i<n\le n(r+q)\le w_i(C).
		$$
		Thus \((0,0)\) is the only neighbour of each vertex in \(I_+(a)\). By Theorem~\ref{thm:matching},
		$$
		r(a)=\operatorname{Match}(G_a)=1.
		$$
		Consequently, \eqref{eq:generic} gives generic multiplicities
		\((1,g-1)\) at \(a\) and \(a+1\).
		The error at \(a\) is therefore \(g-1\).
	\end{example}

	\subsection*{AI methodology}
	We used ChatGPT-6.3 Astra (OpenAI) in the research and preparation of
	this manuscript. The AI tool proposed the result of Theorem~\ref{thm:matching}
	in \S\ref{sec:matching}, which identifies the generic rank \(r(a)\) with
	the maximum size of a matching in \(G_a\). It also helped develop
	the proof, including the argument that the leading monomial in the
	determinant cannot cancel. We also used it to generate the examples
	in \S\ref{sec:example}, simplify the argument in \S\ref{sec:dimensions},
	check proofs, search the literature, and edit the text.
	The authors take full responsibility for the originality, accuracy,
	and integrity of the work.

\end{document}